\documentclass[11pt]{amsart}

\usepackage{amssymb, graphicx}
\usepackage[bookmarksnumbered, colorlinks, plainpages]{hyperref}
\hypersetup{colorlinks=true,linkcolor=cyan, citecolor=cyan, urlcolor=red, pdftoolbar=true}
\usepackage[centertags]{amsmath}
\usepackage{mathrsfs}
\usepackage{amsthm}
\allowdisplaybreaks[4]
\usepackage[top=2cm,bottom=2cm,left=3cm,right=3cm,includehead,includefoot]{geometry}
\usepackage{indentfirst}
\usepackage{cite}
 \newtheorem{thm}{Theorem}[section]
 
 \newtheorem{lem}[thm]{Lemma}
 
 \theoremstyle{definition}
 
 \theoremstyle{remark}

 \numberwithin{equation}{section}

\title[Composition operators and their differences on weighted Bergman-Orlicz spaces]
{Composition operators and their differences on weighted Bergman-Orlicz spaces}

\author[Yucheng Li]{Yucheng Li}
\address{School of Mathematical Sciences, Hebei Normal University, Shijiazhuang 050024, China}
\email{liyucheng@hebtu.edu.cn}

\author[Zhiyu Wang]{Zhiyu Wang}
\address{School of Mathematical Sciences, Hebei Normal University, Shijiazhuang 050024, China}
\email{wangzhiyumath@163.com}

\author[Liankuo Zhao]{Liankuo Zhao}
\address{School of Mathematical Sciences, Shanxi  Normal University, Taiyuan 030031,  China}
\email{lkzhao@sxnu.edu.cn}

\thanks{ This work is supported by the National Natural Science Foundation of China (12171138,12371129)}

\begin{document}

\date{}
\maketitle

\textbf{Abstract}\ \ In this paper, we study the composition operators and their differences on the weighted Bergman-Orlicz spaces $A^{\Psi}_{\omega}(\mathbb{D})$ with Békollé weights. When the Orlicz function $\Psi$ satisfies the $\Delta_{2}$-condition, we first characterize the Carleson measures and vanishing Carleson measures for $A^{\Psi}_{\omega}(\mathbb{D})$. We then use these characterizations to obtain the necessary and sufficient condition for the compactness of composition operators and their differences on $A^{\Psi}_{\omega}(\mathbb{D})$.

\section{Introduction}
Let $\mathbb{D}$ be the open unit disk in the complex plane $\mathbb{C}$. Denote by $H(\mathbb{D})$ the space of holomorphic functions on $\mathbb{D}$ and by $S(\mathbb{D})$ the set of  holomorphic self-maps of $\mathbb{D}$. Each $\varphi\in S(\mathbb{D})$ induces a composition operator $C_{\varphi}$ defined by
 $$C_{\varphi}f=f\circ\varphi,   \qquad f\in H(\mathbb{D}).$$
Composition operators and their differences have been extensively studied on Bergman spaces and Hardy spaces (see, for example, \cite{CCKP,Co,LRW,LTY,MS,Mo,NS,PWLZ,SU1} and the references therein). By Littlewood's subordination principle, every composition operator $C_{\varphi}$ is bounded on standard Bergman spaces and Hardy spaces over $\mathbb{D}$. The research of compactness of composition operators is an important subject. The compactness of composition operators on Hardy-Orlicz spaces and Bergman-Orlicz spaces have also been studied in the literature (see \cite{Ch,Ch1,CS,Ji,LLQR,LLQR2,LLQR1,Li,SS1,SU}). Motivated by these works, we characterize the compactness of corresponding operators on Bergman-Orlicz spaces with Békollé weights. We first recall some basic definitions.

A function $\Psi:[0,\infty)\to[0,\infty)$ is called an Orlicz function if it is convex, non-decreasing, and $\Psi(0)=0$, $\lim_{t\to \infty}\Psi(t)=\infty$.
Throughout this paper, we also assume that $\Psi$ is continuous at $0$, strictly convex, strictly increasing and
$$ \frac{t}{\Psi(t)} =O(1) \,\,\,\,\,\, as \,\,\,\,\, t\rightarrow\infty. $$

We say that $\Psi$ satisfies the $ \Delta_{2}$-condition if there exists a constant $C>1$ such that
\begin{align} \label{eq: condition}
  \Psi (2t) & \leq C \Psi (t), \qquad t>0.
\end{align}
It follows from the $ \Delta_{2}$-condition that, for each $B>0$, there exists a constant $C=C(B)>0$ such that
\begin{align}\label{eq: remark}
   \frac{1}{C}\Psi(t) & \leq\Psi(Bt)\leq C \Psi(t), \qquad t>0,
\end{align}
see Remarks 2(a) following Theorem 4.11 in {\rm\cite{LLQR2}}.

Let $\omega$ be a positive locally integrable function on $\mathbb{D}$, and let $ {\rm d}A(z)=\frac{1}{\pi}{\rm d}x{\rm d}y$ denote the normalized area measure on $\mathbb{D}$.
The weighted Bergman-Orlicz space $A^{\Psi}_{\omega}(\mathbb{D})$ consists of all holomorphic functions $f\in H(\mathbb{D})$ for which
$$\int _ {\mathbb{D}} \Psi \bigg( \frac { | f (z) | } { C } \bigg) \omega(z) {\rm d}A (z) < + \infty$$
for some $C>0$. It is equipped with the Luxemburg norm
$$\|f\|_{A^{\Psi}_{\omega}(\mathbb{D})}=\inf\bigg\{C>0: \int _ { \mathbb{D} } \Psi \bigg( \frac { | f (z) | } { C } \bigg) \omega(z) {\rm d} A (z) \leq1\bigg\}.$$
For $\Psi(t)=t^p$ and $1\leq p<\infty$, the space becomes the weighted Bergman space $A^{p}(\omega)$  with
 $$\| f \| _ {A^{p}(\omega)} ^{p} = \int _ { \mathbb { D } } | f (z)| ^{p} \omega(z)  {\rm d} A (z).$$

The weights considered in this paper are the so-called Békollé classes, which arise in the study of weighted Bergman projections \cite{Be,BB,PR}. More precisely, let $p_{0}>1$ and $\alpha>-1$. A positive locally integrable function $\omega$ belongs to the Békollé class $B_{p_{0}}(\alpha)$ if
 $$[\omega]_{p_0}:=\sup_{S (\theta , h ) }\frac{\int_{S (\theta , h ) }\omega {\rm d} A_{\alpha} }{\int_{S (\theta  , h ) } {\rm d} A_{\alpha} }\bigg(\frac{\int_{S (\theta, h ) }\omega^{-\frac{p_{0}'}{p_{0}}} {\rm d} A_{\alpha} }{\int_{S (\theta, h ) } {\rm d} A_{\alpha}}\bigg)^{\frac{p_{0}}{p_{0}'}}<\infty,   \,\,\,\,\,\,  \theta\in[0,2\pi], \,\,\, h \in (0,1), $$
where ${\rm d} A_{\alpha}(z)=(\alpha+1)(1-|z|^{2})^{\alpha}{\rm d} A(z)$, $S (\theta , h )$ denotes the Carleson square $$S(\theta , h ) = \{ z =re^{i\eta}:1-h<r<1, |\theta-\eta | < \pi h \} ,$$
and $\frac{1}{p_{0}}+\frac{1}{p_{0}'}=1$.
For any Borel set $E\subset\mathbb{D}$, write $A_{\alpha}(E)=\int_{E} {\rm d} A_{\alpha}$ and $\omega(E)=\int_{E}\omega {\rm d} A$.

Let $\rho(z,\xi)$ denote the pseudohyperbolic distance between $z$ and $\xi$, that is,
$$\rho(z,\xi)=\left|\frac{z-\xi}{1-z\bar{\xi}}\right|, \qquad z, \xi\in\mathbb{D}.$$
For  $z\in\mathbb{D}$ and $0<r<1$, let $E_{r}(z) $  denote the pseudohyperbolic disk centered at $z$ with radius $r$; that is, $$E_{r}(z) =\{\xi\in\mathbb{D}, \rho(z,\xi)<r\}.$$
The set $E_{r}(z)$ is a Euclidean disk centered at $\frac{(1-r^{2})z}{1-|z|^{2}r^{2}}$ with radius $\frac{(1-|z|^{2})r}{1-|z|^{2}r^{2}}$. For fixed $0<r<1$, we have
\begin{align}\label{eq: area-estimate}
  A(E_{r}(z)) & \asymp(1-|z|^{2})^{2},      \quad  z\in \mathbb{D},
\end{align}
and
\begin{align}\label{eq: kernel-estimate}
 1-|z|^{2}\asymp  1-|\xi|^{2} \asymp |1-\bar{z}\xi|, \qquad  \xi\in E_{r}(z).
\end{align}
The constants in \eqref{eq: area-estimate} and \eqref{eq: kernel-estimate} depend only on $r$ (see, \cite[Sections 4.1 and 4.2]{Zh}).

Fix $0<r<1$, the class $C_{p_{0}}$ consists of weights $\omega$ for which there exists a constant $C>0$ such that
 $$\int_{E_{r}(z)}\omega {\rm d} A \left(\int_{E_{r}(z) }\omega^{-\frac{p_{0}'}{p_{0}}} {\rm d} A \right)^{\frac{p_{0}}{p_{0}'}}\leq C [A(E_{r}(z))]^{p_{0}}.$$
The class $C_{p_{0}}$ is independent of the choice of $0<r<1$. Moreover, $B_{p_0}(\alpha)\subset C_{p_0}$ for every $\alpha>-1$. It follows from \eqref{eq: kernel-estimate} that   $\omega\in C_{p_{0}}$ if $\frac{\omega(z)}{(1-|z|^{2})^{\alpha}}\in B_{p_{0}}(\alpha)$.
For further properties of these weights, we refer to \cite{Co1} and \cite{Co} and the references therein.

Carleson measure is a useful tool in characterizing the boundedness and compactness of composition operators. We note that Carleson embeddings for weighted Bergman spaces are discussed in \cite{Co,Lu}. By using Carleson measure, the compactness of composition operators on Bergman-Orlicz spaces is also considered in \cite{Ji,LLQR1,Ch,OF}. We now introduce the definitions of Carleson measures for  $A^{\Psi}_{\omega}(\mathbb{D})$.

%Unlike the power-growth setting, the behavior of an Orlicz function can influence the compactness of a composition operator. Sharma and Sharma \cite{SS1} considered composition operators on weighted Bergman-Orlicz spaces. Lefèvre et al. \cite{LLQR1} characterized compact composition operators on Bergman-Orlicz spaces by Carleson measure; related results on the ball were obtained by Charpentier \cite{Ch}. Carleson measures are a useful tool for this study. The classical embedding theory for Bergman spaces was developed, among others, by Lucking \cite{Lu}, and Orlicz spaces versions were studied in \cite{LLQR1,Ch}.

Let $\mu$ be a positive Borel measure on $\mathbb{D}$. We say that $\mu$ is a Carleson measure for $A^{\Psi}_{\omega}(\mathbb{D})$ if identity embedding $I_{d} :A^{\Psi}_{\omega}(\mathbb{D})\rightarrow L^{\Psi}_{\mu}(\mathbb{D})$  is bounded; that is, there exists a constant $C>0$ such that for any $f\in A^{\Psi}_{\omega}(\mathbb{D})$,
\begin{align}\label{eq: Carleson measure}
  \|f\|_{L^{\Psi}_{\mu}(\mathbb{D})} & \leq C \|f\|_{A^{\Psi}_{\omega}(\mathbb{D})}.
\end{align}
Here $L^{\Psi}_{\mu}(\mathbb{D})$ is the space of all measurable functions $f$ on $\mathbb{D}$ for which there exists a constant $C>0$ such that
$$\int _ {\mathbb{D}} \Psi \bigg( \frac { | f (z) | } { C } \bigg)  {\rm d}\mu (z) < + \infty.$$
For every $f\in L^{\Psi}_{\mu}(\mathbb{D})$, the Luxemburg norm of $f$ is defined as
$$\|f\|_{L^{\Psi}_{\mu}(\mathbb{D})}=\inf\bigg\{C>0: \int _ { \mathbb{D} } \Psi \bigg( \frac { | f (z) | } { C } \bigg)  {\rm d}\mu (z) \leq1\bigg\}.$$
Moreover, we say that $\mu$ is a vanishing Carleson measure for $A^{\Psi}_{\omega}(\mathbb{D})$ if
identity embedding $I_{d} :A^{\Psi}_{\omega}(\mathbb{D})\rightarrow L^{\Psi}_{\mu}(\mathbb{D})$  is compact; that is, whenever a bounded sequence $\{f_{n}\}$ in $A^{\Psi}_{\omega}(\mathbb{D})$ converges uniformly to $0$ on every compact subset of $\mathbb{D}$, we have $$\lim_{n\to\infty} \|f_{n}\|_{L^{\Psi}_{\mu}(\mathbb{D})}=0. $$
Clearly, a vanishing Carleson measure is necessarily a Carleson measure.

\noindent\textbf{Remark.} If $\Psi$ satisfies the $\Delta_{2}$-condition, then \eqref{eq: Carleson measure} is equivalent to the existence of a constant $C>0$ such that for any $f\in A^{\Psi}_{\omega}(\mathbb{D})$,
$$\int _ {\mathbb{D}} \Psi \bigg( \frac { | f (z) | } {  \|f\|_{A^{\Psi}_{\omega}(\mathbb{D})} } \bigg)  {\rm d}\mu (z)\leq C.$$

The following two theorems characterize Carleson measures and vanishing Carleson measures for $A^{\Psi}_{\omega}(\mathbb{D})$.
\begin{thm}
Let $\Psi$ satisfy the $\Delta_{2}$-condition and suppose that $\frac{\omega(z)}{(1-|z|^{2})^{\alpha}}\in B_{p_{0}}(\alpha)$ for some $p_{0}>1$ and $\alpha>-1$. Let $\mu$ be a finite positive Borel measure on $\mathbb{D}$. Then the following are equivalent:

{\rm (i)}  $\mu$ is a Carleson measure for $A^{\Psi}_{\omega}(\mathbb{D})$;

{\rm (ii)} there exists $C>0$ such that for every $f\in A^{\Psi}_{\omega}(\mathbb{D})$,  $$\int_{\mathbb{D}} \Psi(|f(z)|) {\rm d}\mu (z) \leq C \int_{\mathbb{D}} \Psi(|f(z)|) \omega(z) {\rm d}A (z);$$

{\rm (iii)} for any fixed $0<r<1$, $$\sup_{z\in\mathbb{D}}\frac{\mu(E_{r}(z))}{\omega(E_{r}(z))}<\infty;$$

{\rm (iv)} for every $M>0$,  $$\sup_{z\in\mathbb{D}}\mu(E_{r}(z))\Psi\left(M\Psi^{-1}\left(\frac{1}{\omega(E_{r}(z))}\right)\right)<\infty.$$

\end{thm}

\begin{thm}
Let $\Psi$ satisfy the $\Delta_{2}$-condition and suppose that $\frac{\omega(z)}{(1-|z|^{2})^{\alpha}}\in B_{p_{0}}(\alpha)$ for some $p_{0}>1$ and $\alpha>-1$. Let $\mu$ be a finite positive Borel measure on $\mathbb{D}$. Then the following are equivalent:

{\rm (i)} $\mu$ is a vanishing Carleson measure for $A^{\Psi}_{\omega}(\mathbb{D})$;

{\rm (ii)} for any fixed $0<r<1$, $$\lim_{|z|\to1}\frac{\mu(E_{r}(z))}{\omega(E_{r}(z))}=0;$$

{\rm (iii)} for every $M>0$, $$\lim_{|z|\to1}\mu(E_{r}(z))\Psi\left(M\Psi^{-1}\left(\frac{1}{\omega(E_{r}(z))}\right)\right)=0.$$
\end{thm}

We use $\mu_{\varphi,\omega}$ to denote the positive pullback measure on $\mathbb{D}$ defined by $$\mu_{\varphi,\omega}(E)=\int_{\varphi^{-1}(E)} \omega(z) {\rm d}A (z)$$
for every Borel subset $E\subset\mathbb{D}$.

Based on Theorem 1.1 and Theorem 1.2, we characterize the boundedness and compactness of composition operators on $A^{\Psi}_{\omega}(\mathbb{D})$.
\begin{thm}
Let $\Psi$ satisfy the $\Delta_{2}$-condition and suppose that $\frac{\omega(z)}{(1-|z|^{2})^{\alpha}}\in B_{p_{0}}(\alpha)$ for some $p_{0}>1$ and $\alpha>-1$. Let $\varphi\in S(\mathbb{D})$. Then

{\rm (i)}  $C_{\varphi}$ is bounded on $A^{\Psi}_{\omega}(\mathbb{D})$ if and only if, for every $0<r<1$, $$\sup_{z\in\mathbb{D}}\frac{\mu_{\varphi,\omega}(E_{r}(z))}{\omega(E_{r}(z))}<\infty;$$

{\rm (ii)} $C_{\varphi}$ is compact on $A^{\Psi}_{\omega}(\mathbb{D})$ if and only if, for every $0<r<1$,  $$\lim_{|z|\to1}\frac{\mu_{\varphi,\omega}(E_{r}(z))}{\omega(E_{r}(z))}=0.$$
\end{thm}

The compactness of a difference of composition operators $C_{\varphi}-C_{\psi}$ depends not only on the boundary behavior of the individual symbols but also on the pseudohyperbolic distance between their image points.
Moorhouse \cite{Mo}  showed that $C_{\varphi}-C_{\psi}$ is compact on the standard weighted Bergman-Orlicz sapces $A_{\alpha}^{2}(\mathbb{D})$ if and only if
$$ \left[ \frac{1-|z|^2}{1-|\varphi (z)|^2}+ \frac{1-|z|^2}{1-|\psi (z)|^2}\right] \rho _ { \varphi , \psi } (z) \to 0  \qquad    as  \,\,\,\,\,    | z | \to 1 .$$
Compact differences of composition operators have also been studied on Bergman spaces with more general weights (see \cite{LRW,LTY,To}).
To study the compactness of $C_{\varphi}-C_{\psi}$ on $A^{\Psi}_{\omega}(\mathbb{D})$, we define the joint pullback measure $ \omega_{\varphi,\psi}$ by
\begin{align*}
  \omega_{\varphi,\psi}(E) & =\int_{\varphi^{-1}(E)} \Psi(\rho_{\varphi,\psi}(z))\omega(z){\rm d} A (z)+ \int_{\psi^{-1}(E)} \Psi(\rho_{\varphi,\psi}(z))\omega(z){\rm d} A(z)
\end{align*}
for every Borel set $E\subset \mathbb{D}$. Here $\rho_{\varphi,\psi}(z)=\rho(\varphi(z),\psi(z))$ denotes the pseudohyperbolic distance.

The following theorem characterizes the compactness of $C_{\varphi}-C_{\psi}$ in terms of the joint pullback measure above.

\begin{thm}
Suppose that $\Psi$ satisfies the $\Delta_{2}$-condition and  $\frac{\omega(z)}{(1-|z|^{2})^{\alpha}}\in B_{p_{0}}(\alpha)$ for some $p_{0}>1$ and $\alpha>-1$. Let $\varphi, \psi\in S(\mathbb{D})$ and assume that both $C_{\varphi}$ and $C_{\psi}$ are bounded on $A^{\Psi}_{\omega}(\mathbb{D})$. Then $C_{\varphi}-C_{\psi}$ is compact on $A^{\Psi}_{\omega}(\mathbb{D})$ if and only if $\omega_{\varphi,\psi}$  is a vanishing Carleson measure for $A^{\Psi}_{\omega}(\mathbb{D})$.
\end{thm}
For $\Psi(t)=t^p$ with $ p>1$, we have
$$\omega_{\varphi,\psi}(E) =\int_{\varphi^{-1}(E)} \rho_{\varphi,\psi}^p(z)\omega(z){\rm d} A (z)+ \int_{\psi^{-1}(E)} \rho_{\varphi,\psi}^p(z)\omega(z){\rm d} A(z) $$
for every Borel set $E\subset\mathbb{D}$. Under the assumption both $C_{\varphi}$ and $C_{\psi}$ are bounded,  we note that our Theorem 1.4 and the result of Liu, Tong and Yuan \cite{LTY} give the same criterion for the compactness of $C_{\varphi}-C_{\psi}$ when $n=1$ and $1<p_{0}\leq p=q$.

This paper is organized as follows. In Section 2, we collect some lemmas on weighted Bergman-Orlicz spaces that will be used throughout the paper. Section 3 is devoted to the proofs of Theorems 1.1 and 1.2. In Section 4, we prove Theorems 1.3 and 1.4, which characterize the boundedness and compactness of composition operators and the compactness of differences of bounded composition operators under the $\Delta_{2}$-condition.

Throughout the paper, $A\lesssim B$  means $A\leq CB$  for some constant $C>0$.  We write $A\asymp B$ if both $A\lesssim B$ and $B\lesssim A$ hold. The constants appeared are allowed to vary from line to line.

\section{Preliminaries}
In this section, we establish some lemmas that will be used in later sections.

In the following, we will discuss the properties of functions in $A^{\Psi}_{\omega}(\mathbb{D})$. These properties are the extension of the corresponding properties of functions in Bergman-Orlicz spaces.
\begin{lem}\label{le: submean value inequality}
Let $\Psi$ be an Orlicz function satisfying the $\Delta_{2}$-condition and suppose that $\frac{\omega(z)}{(1-|z|^2)^\alpha}\in B_{p_0}(\alpha)$ for some $p_{0}>1$ and $\alpha>-1$.  Fix $0<r<1$, then there exists a constant $C=C(r)>0$ such that
$$\Psi\left(|f(z)|\right)\leq C\frac{1}{\omega(E_{r}(z))} \int_{E_{r}(z)} \Psi\left(|f(\xi)|\right) \omega(\xi) {\rm d}A(\xi) $$
for any $f \in A_{\omega}^{\Psi}(\mathbb{D})$ and $z\in \mathbb{D}$.
\end{lem}
\begin{proof}
Let $f \in A_{\omega}^{\Psi}(\mathbb{D})$ with $\|f\|_{A_{\omega}^{\Psi}(\mathbb{D})}\neq0$. Applying \cite[Lemma 2.1]{TLA}, there exists a constant $C=C(r)>0$ such that
$$|f(z)| \leq  C\frac{1}{\omega(E_{r}(z))} \int_{E_{r}(z)} \Psi\left(|f(\xi)|\right) \omega(\xi) {\rm d}A(\xi) .$$
Since $\Psi$ satisfies the $\Delta_{2}$-condition. By \eqref{eq: remark}, the non-decreasing property of $\Psi$ and Jensen's inequality, we obtain
\begin{align*}
\Psi\left(|f(z)|\right) &\leq \Psi \bigg(C\frac{1}{\omega(E_{r}(z))} \int_{E_{r}(z)} |f(\xi)| \omega(\xi) {\rm d}A(\xi) \bigg)\\
             &\leq C\Psi \bigg(\frac{1}{\omega(E_{r}(z))} \int_{E_{r}(z)} |f(\xi)| \omega(\xi) {\rm d}A(\xi) \bigg)\\
             &\leq C\frac{1}{\omega(E_{r}(z))} \int_{E_{r}(z)} \Psi\left(|f(\xi)|\right) \omega(\xi) {\rm d}A(\xi).
\end{align*}
Hence
\begin{align*}
\Psi\left(|f(z)|\right) & \leq  C\frac{1}{\omega(E_{r}(z))} \int_{E_{r}(z)} \Psi\left(|f(\xi)|\right) \omega(\xi) {\rm d}A(\xi) .  \qedhere
\end{align*}
\end{proof}

\begin{lem}\label{le:difference-estimate}
Let $\Psi$ be an Orlicz function satisfying the $\Delta_{2}$-condition and suppose that $\frac{\omega(z)}{(1-|z|^2)^\alpha}\in B_{p_0}(\alpha)$ for some $p_{0}>1$ and $\alpha>-1$. Let $0 <r_{1}<r_{2}< 1$. Then there exists a constant $C=C(r_{1},r_{2})>0$ such that
$$\Psi(|f(a)-f(b)|)\leq C\frac { \rho ( a , b ) } {\omega(E _ { r_{2}} (a))} \int _ { E _ { r_{2}} (a) } \Psi(| f(\xi)| )\omega(\xi){\rm d} A(\xi) $$
 for any $f \in A_{\omega}^{\Psi}(\mathbb{D})$, $a\in\mathbb{D}$ and $b\in E _ { r_{1}} (a)$.
\end{lem}
 \begin{proof} Let $f \in A_{\omega}^{\Psi}(\mathbb{D})$. Fix $b\in E _ { r_{1}} (a)$.
By \cite[Lemma 2.4]{LTY}, we have
  $$| f (a) - f (b) |\leq C  \frac { \rho ( a , b ) } {\omega(E _ { r_{2}} (a))} \int _ { E _ { r_{2}} (a) } | f(\xi) |\omega(\xi) {\rm d} A(\xi) .$$
Since $\Psi$ satisfies the $\Delta_{2}$-condition and $0\leq\rho< 1$, by the non-decreasing property and convexity  of $\Psi$, together with Jensen's inequality and \eqref{eq: remark}, it follows that
\begin{align*}
  \Psi(|f(a)-f(b)|)& \leq \Psi\left(C\frac {\rho ( a , b)} {\omega(E _ { r_{2}} (a))} \int _ { E _ { r_{2}} (a) } | f(\xi) |\omega(\xi) {\rm d} A(\xi)\right) \\
  & \leq C\frac {\rho ( a , b)} {\omega(E _ { r_{2}} (a))} \int _ { E _ { r_{2}} (a) } \Psi(| f(\xi) |)\omega(\xi) {\rm d} A(\xi).
\end{align*}
Hence
\begin{align*}
  \Psi(|f(a)-f(b)|) & \leq C\frac { \rho ( a , b ) } {\omega(E _ { r_{2}} (a))} \int _ { E _ { r_{2}} (a) } \Psi(| f(\xi)| )\omega(\xi){\rm d} A(\xi) .   \qedhere
\end{align*}
\end{proof}

The following lemma  provides a comparison of the weighted areas of pseudohyperbolic disks( see \cite[Lemma 2.2]{Co}).

\begin{lem}\label{le: weight-C_{p_0}-property}
Let $\frac{\omega(z)}{(1-|z|^2)^\alpha}\in B_{p_0}(\alpha)$ for some $p_{0}>1$ and $\alpha>-1$. Fix $r_{1},r_{2} \in (0,1)$. Then there exists a constant $C=C(r_{1},r_{2},p_{0},[\omega]_{p_0})>0$ such that
$$\frac{1}{C}\omega ( E _ {r_{2}} (z))\leq\omega ( E_ {r_{1}} ( \xi ) ) \leq C \omega ( E _ {r_{2}} (z)) $$
for all $z\in \mathbb{D}$ and $\xi \in E_{r_{2}}(z)$.
\end{lem}

The following lemma characterizes convergence in the Luxemburg norm in terms of the corresponding Orlicz integral (see \cite{KR}).

\begin{lem}\label{le: norm-convergence}
Let $\Psi$ be an Orlicz function satisfying the $\Delta_{2}$-condition. Then, for any sequence $\{f_{n}\}\subset L^{\Psi}_{\mu}(\mathbb{D})$,
$$\lim_{n\to\infty}\|f_n\|_{L^\Psi_{\mu}(\mathbb{D})}=0 \Longleftrightarrow\lim _ { n \to \infty } \int _ { \mathbb{D} }\Psi ( | f _ { n } | )   {\rm d}\mu  = 0 .$$
\end{lem}

In the following, we will give a test function in $A^{\Psi}_{\omega}(\mathbb{D})$ and estimate its Luxemburg norm.
\begin{lem}\label{le: text-function}
Let $\Psi$ be an Orlicz function and suppose that $\frac{\omega(z)}{(1-|z|^2)^{\alpha}} \in B_{p_0}(\alpha)$ for some $p_0 > 1$ and $\alpha> -1$. Let $0<r<1$ and $$f_{z}(\xi)=\bigg(\frac{1-|z|^{2}}{1-\bar{z}\xi}\bigg)^{s}\Psi^{-1}\bigg(\frac{1}{\omega(E_{r}(z))}\bigg),       \,\,\,\,\,\,   z,\xi\in\mathbb{D}.$$

{\rm (i)}  If $s\geq(\alpha+2)p_0$, then
$$\sup_{z\in\mathbb{D}}\|f_{z}\|_{ A^{\Psi}_{\omega}(\mathbb{D}) } \lesssim 1.$$

{\rm (ii)} If $s>(\alpha+2)p_0$, then $f_{z}\to0$ uniformly on compact subsets of $\mathbb{D}$ as $|z|\to1$.

\end{lem}
\begin{proof}
{\rm (i)} Since $|1-\bar{z}\xi| \geq 1-|z||\xi| \geq1-|z|$, we have
$$\frac{1-|z|^{2}}{|1-\bar{z}\xi|}\leq\frac{1-|z|^{2}}{1-|z|}=1+|z|<2.$$
For $s\geq(\alpha+2)p_0$, choose $C\geq2^s$ such that $$\frac{1}{C}\bigg(\frac{1-|z|^{2}}{|1-\bar{z}\xi|}\bigg)^{s}\leq1.$$
By the convexity of $\Psi$ and Lemma 2.1 of \cite{Co}, we obtain
\begin{align*}
  \int _ { \mathbb{D}}\Psi\left(\frac{| f_{z}(\xi) | }{C}\right) \omega(\xi) {\rm d}A(\xi)
  &= \int _ { \mathbb{D}}\Psi \Bigg[\frac{1}{C}\bigg(\frac{1-|z|^{2}}{|1-\bar{z}\xi|}\bigg)^{s}\Psi^{-1}\bigg(\frac{1}{\omega(E_{r}(z))}\bigg) \Bigg] \omega(\xi) {\rm d}A(\xi)\\
  &\leq\frac{1}{C}\int _ { \mathbb{D}} \Big(\frac{1-|z|^{2}}{|1-\bar{z}\xi|} \Big)^{s} \Psi\bigg[\Psi^{-1}\Big(\frac{1}{\omega(E_{r}(z))}\Big)\bigg] \omega(\xi){\rm d}A(\xi)\\
  &= \frac{1}{C}\frac{(1-|z|^{2})^{s}}{\omega(E_{r}(z))}\int _ { \mathbb{D}} \frac{\omega(\xi)}{|1-\bar{z}\xi|^{s}}  {\rm d}A(\xi)\\
  &\leq \frac{C_{1}}{C}\frac{(1-|z|^{2})^{s}}{\omega(E_{r}(z))} \frac{\omega(E_{r}(z))}{(1-|z|)^{s}}\leq \frac{2^sC_{1}}{C},
\end{align*}
where $C_{1}>0$ is a constant depending only on $p_0,r,\alpha$ and $[\omega]_{p_0}$. Taking $C=\max\{2^s,2^sC_{1}\}$, we deduce that $$\int _ { \mathbb{D}}\Psi\left(\frac{|f_{z}(\xi) | }{C}\right) \omega(\xi) {\rm d}A(\xi)\leq1.$$
By the definition of the Luxemburg norm, we obtain
$$\sup_{z\in \mathbb{D}}\|f_{z}\|_{ A^{\Psi}_{\omega}(\mathbb{D}) } \leq C\lesssim 1.$$

{\rm (ii)}
Let $u(\xi)=\frac{\omega(\xi)}{(1-|\xi|^{2})^{\alpha}}\in B_{p_{0}}(\alpha)$. It follows from \cite[Lemma 2.1]{Co} that the Bergman projection is bounded on $L^{p_{0}}(u{\rm d} A_{\alpha})$. Hence, \cite[Lemma 4]{Be} yields
\begin{align}\label{eq: u integrable}
  \int_{\mathbb{D}} u^{-\frac{p'_{0}}{p_{0}}} {\rm d} A_{\alpha} & <\infty.
\end{align}
Applying Hölder's inequality, we obtain
\begin{align*}
  A_{\alpha}(E_{r}(z)) & =\int_{E_{r}(z)} {\rm d} A_{\alpha}\\
   & = \int_{E_{r}(z)} u(\xi)^{\frac{1}{p_{0}}} u(\xi)^{-\frac{1}{p_{0}}} {\rm d} A_{\alpha}(\xi)\\
   & \leq \bigg(\int_{E_{r}(z)} u(\xi) {\rm d} A_{\alpha}(\xi)\bigg)^{\frac{1}{p_{0}}} \bigg(\int_{E_{r}(z)}u(\xi)^{-\frac{p'_{0}}{p_{0}}} {\rm d} A_{\alpha}(\xi)\bigg)^{\frac{1}{p'_{0}}} \\
   & \leq \bigg(\int_{E_{r}(z)} u(\xi) {\rm d} A_{\alpha}(\xi)\bigg)^{\frac{1}{p_{0}}}  \bigg(\int_{\mathbb{D}}u(\xi)^{-\frac{p'_{0}}{p_{0}}} {\rm d} A_{\alpha}(\xi)\bigg)^{\frac{1}{p'_{0}}} .
\end{align*}
By \eqref{eq: u integrable}, we have
\begin{align*}
  A_{\alpha}(E_{r}(z))^{p_{0}} & \lesssim \int_{E_{r}(z)} u(\xi) {\rm d} A_{\alpha} (\xi) \\
   & = (\alpha+1)\int_{E_{r}(z)} \frac{\omega(\xi)}{(1-|\xi|^{2})^{\alpha}} (1-|\xi|^{2})^{\alpha}{\rm d} A (\xi) \\
   & =(\alpha+1)\int_{E_{r}(z)}\omega(\xi){\rm d} A (\xi)=(\alpha+1)\omega(E_{r}(z)).
\end{align*}
From \eqref{eq: area-estimate} and \eqref{eq: kernel-estimate}, $A_{\alpha}(E_{r}(z))\asymp(1-|z|^{2})^{\alpha}A(E_{r}(z))\asymp(1-|z|^{2})^{\alpha+2}$. Thus
\begin{align}\label{eq:w estimate}
  \omega(E_{r}(z)) & \gtrsim A_{\alpha}(E_{r}(z))^{p_{0}}\asymp(1-|z|^{2})^{(\alpha+2)p_{0}},
\end{align}
where the constants are independent of $z$.

For every fixed $\xi\in \mathbb{D}$, the function $\frac{1}{|1-\bar{z}\xi|}$ is bounded on every compact subset of $\mathbb{D}$. By \eqref{eq:w estimate}, the non-decreasing and concavity of $\Psi^{-1}$, it follows that
\begin{align*}
  |f_{z}(\xi)| & = \bigg(\frac{1-|z|^{2}}{|1-\bar{z}\xi|}\bigg)^{s}\Psi^{-1}\bigg(\frac{1}{\omega(E_{r}(z))}\bigg)\\
   & \lesssim  (1-|z|^{2})^{s}\Psi^{-1}\bigg(\frac{1}{(1-|z|^{2})^{(\alpha+2)p_{0}}}\bigg)\\
   & = (1-|z|^{2})^{s-(\alpha+2)p_{0}} \frac{\Psi^{-1}\bigg(\frac{1}{(1-|z|^{2})^{(\alpha+2)p_{0}}}\bigg)}{\frac{1}{(1-|z|^{2})^{(\alpha+2)p_{0}}}}
\end{align*}
for $s>(\alpha+2)p_{0}$. Since $\frac { t } { \Psi ( t )} $ is bounded as $t \to \infty$, $\frac{\Psi^{-1}(t)}{t}$ ia also  bounded as $t \to \infty$. Thus, $f_{z}\to0$ uniformly on compact subsets of $\mathbb{D}$ as $|z|\to1$.
\end{proof}

The following lemma characterizes the compactness of $T$ on $A_{\omega}^{\Psi}(\mathbb{D})$ in terms of sequential convergence.

\begin{lem}\label{le:compactness}
Let $T$ be a finite linear combination of composition operators induced by analytic self-maps of $\mathbb{D}$. Then $T$ is compact on $A_{\omega}^{\Psi}(\mathbb{D})$ if and only if for every bounded sequence $\{f_{n}\}$ in $A_{\omega}^{\Psi}(\mathbb{D})$ and $f_n \to 0$ uniformly on compact subsets of $\mathbb{D}$, we have $\|Tf_{n}\|_{A_{\omega}^{\Psi}(\mathbb{D})} \to 0$ as $n\rightarrow \infty$.
\end{lem}

\begin{proof}
By Lemma \ref{le: submean value inequality} and  Fatou property, the proof of Lemma 2.8 easily follows from the Proposition 3.8 of \cite{LLQR2}.
\end{proof}

\section{Characterization of Carleson measure}
In this section, we will give the proof of Theorem 1.1 and Theorem 1.2.

\begin{proof}[Proof of Theorem 1.1]  We will finish the proof by establishing the following relations:
$$ {\rm (i)} \Rightarrow {\rm (iii)} \Rightarrow  {\rm (ii)} \Rightarrow {\rm (i)}, {\rm (iii)}\Leftrightarrow{\rm (iv)}.$$

 ${\rm (i)}  \Rightarrow {\rm (iii)}$. Suppose that $\mu$ is a Carleson measure. Fix $0<r<1$, we have
\begin{align*}
  \frac { \mu (E_{r}(z)) } { \omega ( E_{r}(z)) }  & = \frac { 1 } { \omega ( E_{r}(z)) } \int_{E_{r}(z)} {\rm d} \mu(\xi) \\
   & = \int_{E_{r}(z)}  \Psi\bigg(\Psi^{-1}\bigg(\frac { 1 } { \omega ( E_{r}(z)) } \bigg)\bigg) {\rm d} \mu(\xi).
\end{align*}
For $\xi\in E_{r}(z)$, it follows from \eqref{eq: kernel-estimate} that $1-|z|^{2}\asymp|1-\bar{z}\xi|$, which implies that $\left(\frac{1-|z|^{2}}{|1-\bar{z}\xi|}\right)^{s}\asymp1$.
Applying Lemma \ref{le: text-function}(i) with $s\geq(\alpha+2)p_{0}$, we obtain
\begin{align}\label{eq:local-measure-ratio-estimate}
  \frac {\mu(E_{r}(z))} { \omega(E_{r}(z))}  & \asymp \int_{E _ {r} ( z )}  \Psi\bigg[\left(\frac{1-|z|^2}{|1-\bar{z}\xi|}\right)^{s}\Psi^{-1}\bigg(\frac { 1 } { \omega ( E _ { r } ( z ) ) } \bigg)\bigg] {\rm d} \mu(\xi)  \nonumber  \\
  & = \int_{E _ {r} ( z )}  \Psi(|f_{z}(\xi)|) {\rm d} \mu(\xi)    \nonumber\\
  & \leq \int_{\mathbb{D}}  \Psi(|f_{z}(\xi)|) {\rm d} \mu(\xi)   \\
   & \lesssim \int_{\mathbb{D}}  \Psi\bigg(\frac{|f_{z}(\xi)|}{\|f_{z}\|_{A^{\Psi}_{\omega}(\mathbb{D})}} \bigg) {\rm d} \mu(\xi)\leq 1. \nonumber
\end{align}
Thus $$\sup_{z\in\mathbb{D}} \frac { \mu (E_{r}(z)) } { \omega (E_{r}(z)) } <\infty.$$

 ${\rm (iii)}  \Rightarrow {\rm (ii)}$. For fixed  $0<r<1$,  assume that $\sup_{z\in\mathbb{D}} \frac { \mu (E_{r}(z)) } { \omega (E_{r}(z)) } <\infty.$

For any $f\in A^{\Psi}_{\omega}(\mathbb{D})$, by Lemma \ref{le: submean value inequality}, Fubini's Theorem and Lemma \ref{le: weight-C_{p_0}-property}, we have
\begin{align}\label{eq:weighted-measure-estimate}
  \int_{\mathbb{D}}  \Psi(|f(z)|) {\rm d} \mu(z) & \lesssim  \int_{\mathbb{D}}  \frac{1}{\omega(E_{r}(z))} \int_{E_{r}(z)}   \Psi(|f(\xi)|) \omega(\xi) {\rm d} A(\xi)  {\rm d} \mu(z)  \nonumber\\
   & =\int_{\mathbb{D}}  \int_{E_{r}(\xi)}  \frac{1}{\omega(E_{r}(z))} {\rm d} \mu(z)  \Psi(|f(\xi)|) \omega(\xi) {\rm d} A(\xi) \nonumber \\
   & \asymp\int_{\mathbb{D}}  \frac{\mu(E_{r}(\xi))}{\omega(E_{r}(\xi))} \Psi(|f(\xi)|) \omega(\xi) {\rm d} A(\xi) \\
   & \lesssim\int_{\mathbb{D}} \Psi(|f(\xi)|) \omega(\xi) {\rm d} A(\xi). \nonumber
\end{align}
Hence, there exists a constant $C>0$ such that
$$ \int_{\mathbb{D}}  \Psi(|f(z)|) {\rm d} \mu(z)\leq C \int_{\mathbb{D}} \Psi(|f(z)|) \omega(z) {\rm d} A(z).$$

${\rm (ii)}  \Rightarrow {\rm (i)}$. To prove that $\mu$ is a Carleson measure, it suffices to show that $$\int_{\mathbb{D}}  \Psi\left(\frac{|f(z)|}{\|f\|_{A^{\Psi}_{\omega}(\mathbb{D})}} \right) {\rm d} \mu(z)\leq C$$ for any $f\in A^{\Psi}_{\omega}(\mathbb{D})$. Assume that $$ \int_{\mathbb{D}}  \Psi(|f(z)|) {\rm d} \mu(z)\leq C \int_{\mathbb{D}} \Psi(|f(z)|) \omega(z) {\rm d} A(z).$$
 Replacing $f$ with $\frac{f}{\|f\|_{A^{\Psi}_{\omega}(\mathbb{D})}}$ for $f\neq0$, we obtain
$$\int_{\mathbb{D}}  \Psi\bigg(\frac{|f(z)|}{\|f\|_{A^{\Psi}_{\omega}(\mathbb{D})}}\bigg) {\rm d} \mu(z)\leq C \int_{\mathbb{D}} \Psi\bigg(\frac{|f(z)|}{\|f\|_{A^{\Psi}_{\omega}(\mathbb{D})}}\bigg) \omega(z) {\rm d} A(z)\leq C.$$
Therefore, $\mu$ is a Carleson measure.

 ${\rm (iii)}\Leftrightarrow {\rm (iv)}$. Since $\Psi$ satisfies the $\Delta_{2}$-condition, it follows from \eqref{eq: remark} that for any fixed $M>0$, there exists a constant $C=C(M)>0$ such that
$$\frac{1}{C}\frac{1}{\omega(E_{r}(z))}\leq\Psi\left(M\Psi^{-1}\left(\frac{1}{\omega(E_{r}(z))}\right)\right)\leq C\frac{1}{\omega(E_{r}(z))}.$$
Consequently
\begin{align}\label{eq:psi-doubling}
  \frac{1}{C}\frac{\mu(E_{r}(z))}{\omega(E_{r}(z))} & \leq\mu(E_{r}(z))\Psi\left(M\Psi^{-1}\left(\frac{1}{\omega(E_{r}(z))}\right)\right)\leq C\frac{\mu(E_{r}(z))}{\omega(E_{r}(z))}.
\end{align}
This implies that
 $$\sup_{z\in\mathbb{D}}\frac{\mu(E_{r}(z))}{\omega(E_{r}(z))}<\infty$$ if and only if $$\sup_{z\in\mathbb{D}}\mu(E_{r}(z))\Psi\left(M\Psi^{-1}\left(\frac{1}{\omega(E_{r}(z))}\right)\right)<\infty.$$
 The proof of Theorem 1.1  is complete.
\end{proof}

Next, we prove the corresponding characterization for vanishing Carleson measure.

\begin{proof}[Proof of Theorem 1.2]
${\rm (i)}  \Rightarrow {\rm (ii)}$. Assume that $\mu$ is a vanishing Carleson measure. Fix $0<r<1$.
For $s>(\alpha+2)p_{0}$ and $z\in\mathbb{D}$, let $$f_{z}(\xi)=\bigg(\frac{1-|z|^{2}}{1-\bar{z}\xi}\bigg)^{s}\Psi^{-1}\bigg(\frac{1}{\omega(E_{r}(z))}\bigg), \qquad \xi\in\mathbb{D}. $$
By Lemma \ref{le: text-function}, we have $\|f_{z}\|_{A^{\Psi}_{\omega}(\mathbb{D})}\lesssim1$ and $f_{z}\to0$ uniformly on compact subsets of $\mathbb{D}$ as $|z|\to1$.

Since $\mu$ is a vanishing Carleson measure, the embedding $I_{d}:A^{\Psi}_{\omega}(\mathbb{D})\to L^{\Psi}_{\mu}(\mathbb{D})$ is compact. Therefore,  we have $\lim_{|z|\to1} \|f_{z}\|_{L^{\Psi}_{\mu}(\mathbb{D})}=0$. Furthermore, by Lemma \ref{le: norm-convergence}, we obtain $ \lim_{|z|\to1}\int_{\mathbb{D}}  \Psi(|f_{z}(\xi)|) {\rm d} \mu(\xi)=0$.
Combining this with \eqref{eq:local-measure-ratio-estimate}, we get
$$\frac { \mu ( E _ {r} ( z ) ) } { \omega ( E _ { r } ( z ) ) }\lesssim \int_{\mathbb{D}}  \Psi(|f_{z}(\xi)|) {\rm d} \mu(\xi).$$
Hence
$$\lim_{|z|\to1} \frac { \mu ( E _ {r} ( z ) ) } { \omega ( E _ { r } ( z ) ) } =0.$$

${\rm (ii)}  \Rightarrow {\rm (i)}$. Assume that $\lim_{|z|\to1}\frac { \mu ( E _ {r} ( z ) ) } { \omega ( E _ { r } ( z ) ) }=0 $. To prove that $\mu$ is a vanishing Carleson measure, it suffices to show that $I_{d}:A^{\Psi}_{\omega}(\mathbb{D})\rightarrow L^{\Psi}_{\mu}(\mathbb{D})$ is compact. Let $\{f_n\}$ be an arbitrary sequence in $A^{\Psi}_{\omega}(\mathbb{D})$ such that $\sup_{n} \|f_n\|_{A^{\Psi}_{\omega}(\mathbb{D})} \leq 1$ and $f_n\rightarrow0$ uniformly on compact subsets of  $\mathbb{D}$. By Lemma \ref{le: norm-convergence}, we need only to prove that $\lim_{n\to\infty}\int_{\mathbb{D}} \Psi(|f_n(z)|) {\rm d} \mu(z)=0$.

Since $\lim_{|\xi|\to1}\frac { \mu ( E _ {r} ( \xi ) ) } { \omega ( E _ { r } (\xi ) ) }=0 $, for every $\varepsilon>0$, there exists $0<\delta<1$ such that whenever $|\xi|>\delta$,
$$\frac { \mu ( E _ {r} (\xi ) ) } { \omega ( E _ { r } (\xi ) ) }<\varepsilon.$$
Moreover, since $f_n\rightarrow0$ uniformly on compact subsets of $\mathbb{D}$ and $\Psi(0)=0$, we have
$$\lim_{n\to\infty}\int_{|\xi|\leq\delta} \frac{\mu(E_{r}(\xi))}{\omega(E_{r}(\xi))} \Psi(|f_n(\xi)|) \omega(\xi) {\rm d} A(\xi)=0.$$
Combining this with \eqref{eq:weighted-measure-estimate} yields
\begin{align*}
\limsup_{n\to\infty}\int_{\mathbb{D}}  \Psi(|f_n(z)|) {\rm d} \mu(z)  & \lesssim \limsup_{n\to\infty}\bigg(\int_{|\xi|\leq\delta} + \int_{|\xi|>\delta}\bigg)\frac{\mu(E_{r}(\xi))}{\omega(E_{r}(\xi))} \Psi(|f_n(\xi)|) \omega(\xi) {\rm d} A(\xi) \\
   & \lesssim \varepsilon \limsup_{n\to\infty}\int_{|\xi|>\delta} \Psi(|f_n(\xi)|) \omega(\xi) {\rm d} A(\xi)  \\
   & \leq \varepsilon \limsup_{n\to\infty}\int_{\mathbb{D}} \Psi(|f_n(\xi)|) \omega(\xi) {\rm d} A(\xi) \leq\varepsilon.
\end{align*}
Letting $\varepsilon \to 0$, we conclude that $\lim_{n\to\infty}\int_{\mathbb{D}} \Psi(|f_n(z)|) {\rm d} \mu(z)=0$. Therefore, $\mu$ is a vanishing Carleson measure.

${\rm (ii)} \Leftrightarrow {\rm (iii)}$. It follows from \eqref{eq:psi-doubling} that, for each $M>0$,
 $$\lim_{|z|\to1}\frac{\mu(E_{r}(z))}{\omega(E_{r}(z))}=0$$ if and only if $$\lim_{|z|\to1}\mu(E_{r}(z))\Psi\left(M\Psi^{-1}\left(\frac{1}{\omega(E_{r}(z))}\right)\right)=0.$$
This completes the proof of Theorem 1.2.
\end{proof}

\section{Proofs of Theorems 1.3 and 1.4}
In this section we will prove Theorems 1.3 and 1.4.

For $\varphi\in S(\mathbb{D})$ and $f\in H(\mathbb{D})$, the connection between composition operators and Carleson measures is expressed by the following identity
\begin{align}\label{eq:change-of-variable}
\int _ { \mathbb{D} } \Psi\bigg(\frac{ | f \circ \varphi (z) |}{C}\bigg) {\rm d} \mu (z) = \int _ { \mathbb{D} } \Psi\bigg(\frac{| f (z) |}{C} \bigg)  {\rm d}( \mu \circ \varphi ^{- 1})  (z),
\end{align}
where $ \mu  \circ \varphi ^{- 1}$ is the pullback measure given by $ (\mu \circ \varphi ^{- 1})(E)=\mu(\varphi ^{- 1}(E))$ for every Borel set $E\subset\mathbb{D} $.

\begin{proof}[Proof of Theorem 1.3]
By Theorems 1.1 and 1.2, it suffices to show that the boundedness (compactness) of the canonical embedding $I_{d}: A^{\Psi}_{\omega}(\mathbb{D})\rightarrow L^{\Psi}_{\mu_{\varphi,\omega}}(\mathbb{D})$ is equivalent to that of the composition operator $C_{\varphi}$ on $ A^{\Psi}_{\omega}(\mathbb{D})$.
Indeed, from the definition of the pullback measure $\mu_{\varphi,\omega}$, the Luxemburg norm and \eqref{eq:change-of-variable}, we have
\begin{align*}
  \|C_{\varphi}f\|_{A^{\Psi}_{\omega}(\mathbb{D})} & =\inf\left\{C>0: \int_{\mathbb{D}} \Psi\bigg(\frac{|C_{\varphi}f(z)|}{C}\bigg) \omega(z) {\rm d} A(z) \leq1 \right\} \nonumber \\
   & =\inf\left\{C>0: \int_{\mathbb{D}} \Psi\bigg(\frac{|f\circ\varphi(z)|}{C}\bigg) \omega(z) {\rm d} A(z) \leq1 \right\} \nonumber \\
   & =\inf\left\{C>0: \int_{\mathbb{D}} \Psi\bigg(\frac{|f(z)|}{C}\bigg) \omega(z) {\rm d} A\circ\varphi^{-1}(z) \leq1 \right\} \nonumber \\
   &  =\inf\left\{C>0: \int_{\mathbb{D}} \Psi\bigg(\frac{|f(z)|}{C}\bigg)  {\rm d} \mu_{\varphi,\omega}(z) \leq1 \right\} \nonumber \\
   & =\|f\|_{L^{\Psi}_{\mu_{\varphi,\omega}}(\mathbb{D})}
\end{align*}
for every $f\in A^{\Psi}_{\omega}(\mathbb{D})$. This completes the proof of Theorem 1.3.
\end{proof}

In order to prove Theorem 1.4, for $0<\delta<1$, we denote $$G_{\delta}=\{z\in \mathbb{D}: \rho_{\varphi,\psi}(z)=\rho(\varphi(z),\psi(z))<\delta\}.$$
\begin{proof}[Proof of Theorem 1.4]
 For sufficiency, assume that $\omega_{\varphi,\psi}$  is a vanishing Carleson measure. Let $\{f_{n}\}$ be a sequence in $A^{\Psi}_{\omega}(\mathbb{D})$ such that $\|f_{n}\|_{A^{\Psi}_{\omega}(\mathbb{D})}\leq 1$ and $f_{n}\to 0$ uniformly on compact subsets of $\mathbb{D}$. By Lemma \ref{le:compactness}, it suffices to show that $\|(C_{\varphi}-C_{\psi})f_{n}\|_{A^{\Psi}_{\omega}(\mathbb{D})}\to0$. By Lemma \ref{le: norm-convergence}, it is enough to verify that $\int_{\mathbb{D}} \Psi(|(C_{\varphi}-C_{\psi})f_{n}(z)|)\omega(z){\rm d} A(z)\to0$.

Fix $0< r_1<r_2<1$, and put $r=r_2$. Let $0<\delta<r_1$. Write
\begin{align*}
  I_{n} & =\int_{G_{\delta}} \Psi(|(C_{\varphi}-C_{\psi})f_{n}(z)|)\omega(z){\rm d} A(z), \\
  II_{n} & =\int_{\mathbb{D}\backslash G_{\delta}} \Psi(|(C_{\varphi}-C_{\psi})f_{n}(z)|)\omega(z){\rm d} A(z).
\end{align*}
Hence
\begin{align*}
  &\limsup_{n\to\infty}\int_{\mathbb{D}} \Psi(|(C_{\varphi}-C_{\psi})f_{n}(z)|)\omega(z){\rm d} A(z) \\
  & = \limsup_{n\to\infty}(I_{n}+II_{n})\leq\limsup_{n\to\infty}I_{n}+\limsup_{n\to\infty}II_{n} =I+II.
\end{align*}
 We first estimate $ II_{n}$. Using the non-decreasing property and convexity of $\Psi$ as well as the $\Delta_{2}$-condition, we obtain
 \begin{align*}
    II_{n} & \leq  \int_{\mathbb{D}\backslash G_{\delta}} \Psi(|f_{n}(\varphi(z))|+|f_{n}(\psi(z))|)\omega(z){\rm d} A(z)\\
    & \leq C \int_{\mathbb{D}\backslash G_{\delta}} \bigg(\Psi(|f_{n}(\varphi(z))|)+\Psi(|f_{n}(\psi(z))|) \bigg)\omega(z){\rm d} A(z).
 \end{align*}
For $z\in \mathbb{D}\backslash G_{\delta}$, we have $\Psi(\rho_{\varphi,\psi}(z))\geq\Psi(\delta)$, i.e. $1\leq \frac{\Psi(\rho_{\varphi,\psi}(z))}{\Psi(\delta)}$. Hence
\begin{align*}
 II_{n} & \leq \frac{C}{\Psi(\delta)}\int_{\mathbb{D}\backslash G_{\delta}} \bigg(\Psi(|f_{n}(\varphi(z))|)+\Psi(|f_{n}(\psi(z))|) \bigg)\Psi(\rho_{\varphi,\psi}(z)) \omega(z){\rm d} A(z) \\
   & \leq \frac{C}{\Psi(\delta)}\int_{\mathbb{D}} \Psi(|f_{n}(z)|){\rm d} \omega_{\varphi,\psi}(z).
\end{align*}
Since $\omega_{\varphi,\psi}$  is a vanishing Carleson measure, Theorem 1.2 and Lemma \ref{le: norm-convergence} yields
$$\lim_{n\to\infty}\int_{\mathbb{D}} \Psi(|f_{n}(z)|){\rm d} \omega_{\varphi,\psi}(z)=0.$$
Therefore, for each fixed $\delta>0$,
\begin{align}\label{eq: II compact estimate}
 II&= \lim_{n\to\infty} II_{n}=0.
\end{align}

For $I_{n}$. Applying Lemma \ref{le:difference-estimate} with $a=\varphi(z)$, $b=\psi(z)$, and $r=r_2$, we obtain
$$I_{n} \leq C \int_{G_{\delta}} \frac{\rho_{\varphi,\psi}(z)}{\omega(E_{r}(\varphi(z)))}\int_{E_{r}(\varphi(z))}\Psi(|f_{n}(\xi)|)\omega(\xi){\rm d} A(\xi)  \omega(z){\rm d} A(z).$$
It follows from Fubini's Theorem and Lemma \ref{le: weight-C_{p_0}-property} that
\begin{align*}
   I_{n}
   & \leq C \int_{\mathbb{D}} \int_{G_{\delta}\cap\varphi^{-1}(E_{r}(\xi))} \frac{\rho_{\varphi,\psi}(z)}{\omega(E_{r}(\varphi(z)))} \omega(z){\rm d} A(z)\Psi(|f_{n}(\xi)|)\omega(\xi){\rm d} A(\xi) \\
   & \leq  C \int_{\mathbb{D}} \int_{G_{\delta}\cap\varphi^{-1}(E_{r}(\xi))} \rho_{\varphi,\psi}(z) \omega(z){\rm d} A(z)\frac{\Psi(|f_{n}(\xi)|)}{\omega(E_{r}(\xi))}\omega(\xi){\rm d} A(\xi) \\
   & \leq C \delta\int_{\mathbb{D}} \int_{G_{\delta}\cap\varphi^{-1}(E_{r}(\xi))} \omega(z){\rm d} A(z)\frac{\Psi(|f_{n}(\xi)|)}{\omega(E_{r}(\xi))}\omega(\xi){\rm d} A(\xi) \\
   & \leq C \delta\int_{\mathbb{D}} \frac{\mu_{\varphi,\omega}(E_{r}(\xi))}{\omega(E_{r}(\xi))}\Psi(|f_{n}(\xi)|)\omega(\xi){\rm d} A(\xi).
\end{align*}
The same estimate holds with the roles of $\varphi$ and $\psi$ interchanged. Thus
\begin{align*}
  I_{n} & \leq  C \delta\int_{\mathbb{D}} \left(\frac{\mu_{\varphi,\omega}(E_{r}(\xi))}{\omega(E_{r}(\xi))}+\frac{\mu_{\psi,\omega}(E_{r}(\xi))}{\omega(E_{r}(\xi))}\right) \Psi(|f_{n}(\xi)|)\omega(\xi){\rm d} A(\xi).
\end{align*}
By the boundedness of $C_{\varphi}$ and $C_{\psi}$ on $A^{\Psi}_{\omega}(\mathbb{D})$, Theorem 1.3 ensures that corresponding pullback measures $\mu_{\varphi,\omega}$ and $\mu_{\psi,\omega}$
 are Carleson measures, that is
$$\sup_{\xi\in\mathbb{D}}\frac{\mu_{\varphi,\omega}(E_{r}(\xi))}{\omega(E_{r}(\xi))}<\infty \qquad \text{and}\qquad \sup_{\xi\in\mathbb{D}}\frac{\mu_{\psi,\omega}(E_{r}(\xi))}{\omega(E_{r}(\xi))}<\infty.$$
It follows that
\begin{align*}
  I_{n} & \lesssim \delta\int_{\mathbb{D}}\Psi(|f_{n}(\xi)|)\omega(\xi){\rm d} A(\xi)\leq \delta.
\end{align*}
Taking the upper limit, we have
\begin{align}\label{eq:I compact estimate}
  I=\limsup_{n\to\infty} I_{n} & \lesssim \delta.
\end{align}
Combining  \eqref{eq: II compact estimate} and \eqref{eq:I compact estimate}, we arrive at
$$\limsup_{n\to\infty}\int_{\mathbb{D}} \Psi(|(C_{\varphi}-C_{\psi})f_{n}(z)|)\omega(z){\rm d} A(z)\lesssim \delta.$$
Letting $\delta\to0$, we conclude that $\lim_{n\to\infty}\int_{\mathbb{D}} \Psi(|(C_{\varphi}-C_{\psi})f_{n}(z)|)\omega(z){\rm d} A(z)=0$.
By Lemma \ref{le: norm-convergence}, we obtain $$\lim_{n\to\infty} \|(C_{\varphi}-C_{\psi})f_{n}\|_{A^{\Psi}_{\omega}(\mathbb{D})}=0.$$ Hence, $C_{\varphi}-C_{\psi}$ is compact on $A^{\Psi}_{\omega}(\mathbb{D})$.\\

For necessity, assume that  $C_{\varphi}-C_{\psi}$ is compact on $A^{\Psi}_{\omega}(\mathbb{D})$. Let $s>(\alpha+2)p_0$ and $a\in \mathbb{D}$. Set
 $$f_{a}(z)=\bigg(\frac{1-|a|^2}{1-\bar{a}z}\bigg)^{s}\Psi^{-1}\bigg(\frac{1}{\omega(E_{r}(a))}\bigg)$$
 and $$g_{a}(z)=\tau_{a}(z)f_{a}(z),$$
 where $\tau_{a}(z)=\frac{a-z}{1-\bar{a}z}$.
By Lemma \ref{le: text-function}, we have $\|f_{a}\|_{A^{\Psi}_{\omega}(\mathbb{D})}\lesssim1$ and  $f_{a}\to0$ uniformly on compact subsets of $\mathbb{D}$ as $|a|\to1$. Since $|\tau_{a}(z)|\leq 1$, it follows that $|g_{a}(z)|\leq|f_{a}(z)|$. Consequently, $\|g_{a}\|_{A^{\Psi}_{\omega}(\mathbb{D})}\leq\|f_{a}\|_{A^{\Psi}_{\omega}(\mathbb{D})}\lesssim1$ and $g_{a}\to0$ uniformly on compact subsets of $\mathbb{D}$ as $|a|\to1$.

Fix $0<\delta<1$. By the definition of the joint pullback measure, we have
\begin{align*}
  \omega_{\varphi,\psi}(E_{r}(a)) & =\int_{\varphi^{-1}(E_{r}(a))} \Psi(\rho_{\varphi,\psi}(z))\omega(z){\rm d} A (z)+ \int_{\psi^{-1}(E_{r}(a))} \Psi(\rho_{\varphi,\psi}(z))\omega(z){\rm d} A (z)  \\
   & =\int_{\varphi^{-1}(E_{r}(a))\cap \{\rho_{\varphi,\psi}(z)\geq\delta\}} \Psi(\rho_{\varphi,\psi}(z))\omega(z){\rm d} A (z) \\
   &+\int_{\varphi^{-1}(E_{r}(a))\cap \{\rho_{\varphi,\psi}(z)<\delta\}} \Psi(\rho_{\varphi,\psi}(z))\omega(z){\rm d} A (z) \\
   &+ \int_{\psi^{-1}(E_{r}(a))\cap \{\rho_{\varphi,\psi}(z)\geq\delta\}} \Psi(\rho_{\varphi,\psi}(z))\omega(z){\rm d}A (z)\\
   &+ \int_{\psi^{-1}(E_{r}(a))\cap \{\rho_{\varphi,\psi}(z)<\delta\}} \Psi(\rho_{\varphi,\psi}(z))\omega(z){\rm d} A (z).
\end{align*}
Applying the non-decreasing of $\Psi$, we obtain
\begin{align*}
  \int_{\varphi^{-1}(E_{r}(a))\cap \{\rho_{\varphi,\psi}(z)<\delta\}} \Psi(\rho_{\varphi,\psi}(z))\omega(z){\rm d} A (z) & \leq  \int_{\varphi^{-1}(E_{r}(a))\cap \{\rho_{\varphi,\psi}(z)<\delta\}} \Psi(\delta)\omega(z){\rm d} A (z)\\
   & \leq\Psi(\delta)\int_{\varphi^{-1}(E_{r}(a))} \omega(z){\rm d} A (z)\\
   &= \Psi(\delta)\mu_{\varphi,\omega}(E_{r}(a)).
\end{align*}
Hence
\begin{align}\label{eq:I}
  \frac{\int_{\varphi^{-1}(E_{r}(a))\cap \{\rho_{\varphi,\psi}(z)<\delta\}} \Psi(\rho_{\varphi,\psi}(z))\omega(z){\rm d} A (z)}{\omega(E_{r}(a))} & \leq\Psi(\delta)\frac{\mu_{\varphi,\omega}(E_{r}(a))}{\omega(E_{r}(a))}.
\end{align}
Interchanging the roles of $\varphi$ and $\psi$ gives
\begin{align}\label{eq:II}
  \frac{\int_{\psi^{-1}(E_{r}(a))\cap \{\rho_{\varphi,\psi}(z)<\delta\}} \Psi(\rho_{\varphi,\psi}(z))\omega(z){\rm d} A (z)}{\omega(E_{r}(a))} & \leq\Psi(\delta)\frac{\mu_{\psi,\omega}(E_{r}(a))}{\omega(E_{r}(a))}.
\end{align}

For $z\in E_{r}(a)$ and $\xi\in\mathbb{D}$, by the invariance of the pseudohyperbolic distance, we have
\begin{align*}
\rho(z,\xi)= \rho(\tau_{a}(z),\tau_{a}(\xi)) & = \left|\frac{\tau_{a}(z)-\tau_{a}(\xi)}{1-\overline{\tau_{a}(z)}\tau_{a}(\xi)}\right|.
\end{align*}
Since $z\in E_{r}(a)$ and $\xi\in\mathbb{D}$, we get $|\tau_{a}(z)|=|\frac{a-z}{1-\bar{a}z}|=\rho(a,z)<r$ and $|\tau_{a}(\xi)|<1$. Hence
 $$|1-\overline{\tau_{a}(z)}\tau_{a}(\xi)|\geq 1-|\tau_{a}(z)||\tau_{a}(\xi)|\geq 1-r.$$
It follows that
\begin{align*}
  |\tau_{a}(z)-\tau_{a}(\xi)| & \geq(1-r)\rho(z,\xi).
\end{align*}
On the other hand, since $\frac{1-|a|^2}{1-\bar{a}z}=1-\bar{a}\tau_{a}(z)$ and $|\tau_{a}(z)|<r$, $a\in \mathbb{D}$, it follows that
\begin{align*}
  |f_{a}(z)| & = \left(\frac{1-|a|^2}{|1-\bar{a}z|}\right)^{s}\Psi^{-1}\left(\frac{1}{\omega(E_{r}(a))}\right)\\
   & =|1-\bar{a}\tau_{a}(z)|^{s}\Psi^{-1}\left(\frac{1}{\omega(E_{r}(a))}\right)\\
   &\geq (1-|a||\tau_{a}(z)|)^{s}\Psi^{-1}\left(\frac{1}{\omega(E_{r}(a))}\right)\\
   &\geq (1-r)^{s}\Psi^{-1}\left(\frac{1}{\omega(E_{r}(a))}\right).
\end{align*}
Therefore
$$|f_{a}(z)(\tau_{a}(z)-\tau_{a}(\xi))|\geq C_{1}\rho(z,\xi) \Psi^{-1}\left(\frac{1}{\omega(E_{r}(a))}\right)$$
where $C_{1}=(1-r)^{s+1}$.
Moreover,
\begin{align*}
  f_{a}(z)\left(\tau_{a}(z)-\tau_{a}(\xi)\right) & =f_{a}(z)\tau_{a}(z)-f_{a}(z)\tau_{a}(\xi)+f_{a}(\xi)\tau_{a}(\xi)-f_{a}(\xi)\tau_{a}(\xi) \\
   & =g_{a}(z)-g_{a}(\xi)-\tau_{a}(\xi)(f_{a}(z)-f_{a}(\xi)).
\end{align*}
Thus
\begin{align*}
 C_{1}\rho(z,\xi) \Psi^{-1}\left(\frac{1}{\omega(E_{r}(a))}\right) & \leq |f_{a}(z)(\tau_{a}(z)-\tau_{a}(\xi))| \\
   & \leq |g_{a}(z)-g_{a}(\xi)-\tau_{a}(\xi)(f_{a}(z)-f_{a}(\xi))|\\
   & \leq |g_{a}(z)-g_{a}(\xi)|+|\tau_{a}(\xi)||f_{a}(z)-f_{a}(\xi)|\\
   & \leq |g_{a}(z)-g_{a}(\xi)|+|f_{a}(z)-f_{a}(\xi)|.
\end{align*}
It follows from \eqref{eq: remark} that
\begin{align*}
   & \int_{\varphi^{-1}(E_{r}(a))\cap \{\rho_{\varphi,\psi}(z)\geq\delta\}} \Psi\left(|(C_{\varphi}-C_{\psi})f_{a}(z)|+ |(C_{\varphi}-C_{\psi})g_{a}(z)|\right)\Psi(\rho_{\varphi,\psi}(z))\omega(z){\rm d} A (z) \\
    =& \int_{\varphi^{-1}(E_{r}(a))\cap \{\rho_{\varphi,\psi}(z)\geq\delta\}} \Psi\big(|f_{a}(\varphi(z))-f_{a}(\psi(z))|+ |g_{a}(\varphi(z))-g_{a}(\psi(z))|\big)\Psi(\rho_{\varphi,\psi}(z))\omega(z){\rm d} A (z)  \\
    \geq&\int_{\varphi^{-1}(E_{r}(a))\cap \{\rho_{\varphi,\psi}(z)\geq\delta\}} \Psi\left( C_{1}\rho_{\varphi,\psi}(z) \Psi^{-1}\left(\frac{1}{\omega(E_{r}(a))}\right)\right)\Psi(\rho_{\varphi,\psi}(z))\omega(z){\rm d} A (z)\\
    \geq&\int_{\varphi^{-1}(E_{r}(a))\cap \{\rho_{\varphi,\psi}(z)\geq\delta\}} \Psi\left(C_{1}\delta \Psi^{-1}\left(\frac{1}{\omega(E_{r}(a))}\right)\right)\Psi(\rho_{\varphi,\psi}(z))\omega(z){\rm d} A (z)\\
   \geq & C\frac{\int_{\varphi^{-1}(E_{r}(a))\cap \{\rho_{\varphi,\psi}(z)\geq\delta\}} \Psi(\rho_{\varphi,\psi}(z))\omega(z){\rm d} A (z)}{\omega(E_{r}(a))},
\end{align*}
where the constant $C$ depends only on $r,s,\delta$.

Furthermore, noting that $0\leq\rho_{\varphi,\psi}(z)<1 $, using the convexity  and the $\Delta_{2}$-condition of $\Psi$, we have
\begin{align*}
  &\frac{\int_{\varphi^{-1}(E_{r}(a))\cap \{\rho_{\varphi,\psi}(z)\geq\delta\}} \Psi(\rho_{\varphi,\psi}(z))\omega(z){\rm d} A (z)}{\omega(E_{r}(a))}\\
  \leq &\frac{1}{C}\int_{\varphi^{-1}(E_{r}(a))\cap \{\rho_{\varphi,\psi}(z)\geq\delta\}} \Psi\left(|(C_{\varphi}-C_{\psi})f_{a}(z)|+ |(C_{\varphi}-C_{\psi})g_{a}(z)|\right)\Psi(\rho_{\varphi,\psi}(z))\omega(z){\rm d} A (z)\\
  \leq &\frac{\Psi(1)}{C}\int_{\mathbb{D}} \Psi\left(|(C_{\varphi}-C_{\psi})f_{a}(z)|+ |(C_{\varphi}-C_{\psi})g_{a}(z)|\right)\omega(z){\rm d} A (z)\\
  \leq &\frac{\Psi(1)}{C}\int_{\mathbb{D}} \bigg(\Psi\left(|(C_{\varphi}-C_{\psi})f_{a}(z)|\right)+ \Psi\left(|(C_{\varphi}-C_{\psi})g_{a}(z)|\right)\bigg)\omega(z){\rm d} A (z).
\end{align*}
Recall that $f_{a}$, $g_{a}$ are bounded in $A^{\Psi}_{\omega}(\mathbb{D})$ and converge to $0$ uniformly on compact subsets of $\mathbb{D}$ as $|a|\to1$, by Lemma \ref{le:compactness}, the compactness of $C_{\varphi}-C_{\psi}$ implies that $$ \|(C_{\varphi}-C_{\psi})f_{a}\|_{A^{\Psi}_{\omega}(\mathbb{D})}\to0$$
and $$ \|(C_{\varphi}-C_{\psi})g_{a}\|_{A^{\Psi}_{\omega}(\mathbb{D})}\to0$$
as $|a|\to1$.
By Lemma \ref{le: norm-convergence}, we obtain
$$\int_{\mathbb{D}} \Big(\Psi(|(C_{\varphi}-C_{\psi})f_{a}(z)|)+ \Psi(|(C_{\varphi}-C_{\psi})g_{a}(z)|)\Big)\omega(z){\rm d} A (z)\to0, \quad \text{as} \,\, |a|\to1.$$
Therefore, for any fixed $0<\delta<1$, we deduce that
\begin{align}\label{eq:III}
  \lim_{|a|\to1}\frac{\int_{\varphi^{-1}(E_{r}(a))\cap \{\rho_{\varphi,\psi}(z)\geq\delta\}}\Psi(\rho_{\varphi,\psi}(z)) \omega(z){\rm d} A (z)}{\omega(E_{r}(a))} & =0.
\end{align}
Similarly, interchanging the roles of $\varphi$ and $\psi$, we obtain
\begin{align}\label{eq:IV}
  \lim_{|a|\to1}\frac{\int_{\psi^{-1}(E_{r}(a))\cap \{\rho_{\varphi,\psi}(z)\geq\delta\}} \Psi(\rho_{\varphi,\psi}(z))\omega(z){\rm d} A (z)}{\omega(E_{r}(a))} & =0.
\end{align}
Combining \eqref{eq:I},\eqref{eq:II},\eqref{eq:III} and \eqref{eq:IV}, we get
\begin{align*}
  \limsup_{|a|\to1} \frac{\omega_{\varphi,\psi}(E_{r}(a))}{\omega(E_{r}(a))}& \leq  \limsup_{|a|\to1} \Psi(\delta) \left(\frac{\mu_{\varphi,\omega}(E_{r}(a))}{\omega(E_{r}(a))}+\frac{\mu_{\psi,\omega}(E_{r}(a))}{\omega(E_{r}(a))}\right).
\end{align*}
The boundedness of $C_{\varphi}$ and $C_{\psi}$ on $A^{\Psi}_{\omega}(\mathbb{D})$, together with Theorem 1.3, ensures that corresponding pullback measures $\mu_{\varphi,\omega}$ and $\mu_{\psi,\omega}$ are Carleson measures. In particular,
$$\sup_{a\in\mathbb{D}}\frac{\mu_{\varphi,\omega}(E_{r}(a))}{\omega(E_{r}(a))}<\infty \qquad \text{and}\qquad \sup_{a\in\mathbb{D}}\frac{\mu_{\psi,\omega}(E_{r}(a))}{\omega(E_{r}(a))}<\infty.$$
Consequently,
$$  \limsup_{|a|\to1} \frac{\omega_{\varphi,\psi}(E_{r}(a))}{\omega(E_{r}(a))} \leq  C_{2} \Psi(\delta).$$
By the continuity of $\Psi$ at $0$ and $\Psi(0)=0$, letting $\delta\to0$ gives
$$  \lim_{|a|\to1} \frac{\omega_{\varphi,\psi}(E_{r}(a))}{\omega(E_{r}(a))} =0.$$
Theorem 1.2 implies that  $\omega_{\varphi,\psi}$  is a vanishing Carleson measure. This completes the proof of Theorem 1.4.
\end{proof}

\end{document}